\documentclass[11pt,a4paper]{amsart}

\usepackage[margin=65.28bp]{geometry}
\usepackage{amsmath,amssymb,amsthm,mathtools,dsfont}
\usepackage[colorlinks,linkcolor=blue,anchorcolor=blue,citecolor=blue]{hyperref}

\newcommand{\NN}{\mathbb{N}}
\newcommand{\ZZ}{\mathbb{Z}}
\newcommand{\RR}{\mathbb{R}}
\newcommand{\CA}{\mathcal{A}}
\newcommand{\CC}{\mathcal{C}}
\newcommand{\CE}{\mathcal{E}}
\newcommand{\CM}{\mathcal{M}}
\newcommand{\CR}{\mathcal{R}}
\newcommand{\CS}{\mathcal{S}}
\DeclareMathOperator{\1}{\mathds{1}}

\theoremstyle{plain}
\newtheorem{theorem}{Theorem}[section]
\newtheorem{corollary}[theorem]{Corollary}
\newtheorem{lemma}[theorem]{Lemma}
\newtheorem{proposition}[theorem]{Proposition}

\numberwithin{equation}{section}

\allowdisplaybreaks

\hypersetup{
    unicode   = true,
    pdftitle  = {Poissonian correlations for αn\textasciicircum θ and lattice points. I. Pair correlation},
    pdfauthor = {Hongliang Wang}
}

\title[Poissonian pair correlation and lattice points]{Poissonian correlations for $\alpha n^\theta$ and lattice points.\\I. Pair correlation}

\author{Hongliang Wang}
\address{Department of Mathematics and Statistics, University of Turku, Turku, Finland}
\email{hongliang.wang00@gmail.com}

\begin{document}

\begin{abstract}
For every $\alpha>0$, we establish Poissonian pair correlation for the sequence $(\alpha n^\theta)_{n\in\NN}$ whenever $0<\theta<77/208=0.37019\dots$. This improves the ranges $0<\theta<14/41=0.34146\dots$ and $0<\theta<43/117=0.36752\dots$ previously established by Lutsko, Sourmelidis and Technau and by Radziwi{\l}{\l} and Shubin, respectively. We develop a new approach to this problem, reducing it to counting lattice points in thin regions between nearby level curves of a power-difference function. The main ingredient is a second-moment estimate for the corresponding lattice-point errors, obtained using Huxley's estimate for sums of the sawtooth function. The resulting framework, under suitable conjectural estimates, would also yield Poissonian pair correlation throughout the natural range $0<\theta<1/2$.
\end{abstract}

\maketitle

\tableofcontents

\section{Introduction}

A sequence $(x_n)_{n\in\NN}$ of real numbers is said to have \emph{Poissonian pair correlation} if for any $s>0$, 
    \[
    \lim_{N\to\infty}\frac{1}{N}\#\left\{1\leq m\neq n\leq N:\|x_m-x_n\|\leq\frac{s}{N}\right\} = 2s, 
    \]
where $\|\cdot\|$ denotes the distance to the nearest integer. 

In their seminal work, Rudnick and Sarnak~\cite{RS98} proved that there exists a set $P\subseteq\RR$ of full Lebesgue measure such that, for every $\alpha\in P$ and integer $d\geq2$, the sequence $(\alpha n^d)_{n\in\NN}$ has Poissonian pair correlation. 

A substantial body of subsequent work has extended such results to more general families of sequences. One direction concerns polynomial sequences. Boca and Zaharescu~\cite{BZ00} extended the metric Poissonian pair correlation result for monomial sequences to sequences $(\alpha p(n))_{n\in\NN}$, where $p$ is a polynomial over $\ZZ$ of degree at least $2$. More recently, Kerr and the author~\cite{KW25+} established the corresponding result for polynomials $p$ over $\RR$ of degree at least $2$. 

Another direction, more closely related to the present paper, concerns sequences of real powers. Aistleitner, El-Baz and Munsch~\cite{AEM21} proved that, for every fixed $\theta>1$, the sequence $(\alpha n^\theta)_{n\in\NN}$ has Poissonian pair correlation for almost every $\alpha\in\RR$. Rudnick and Technau~\cite{RT22} subsequently established the same conclusion for every fixed $0<\theta<1$. 

In contrast to these almost-everywhere results, establishing Poissonian pair correlation for explicitly defined sequences is considerably more difficult, and very few such results are known. Significant progress has been made only in recent years. In particular, Lutsko, Sourmelidis and Technau~\cite{LST25} obtained the first general deterministic result for the sequences of real powers $(\alpha n^\theta)_{n\in\NN}$, proving that they have Poissonian pair correlation for every $\alpha>0$ and $0<\theta<14/41$. Radziwi{\l}{\l} and Shubin~\cite{RS24} subsequently extended this range to $0<\theta<43/117$. 

The main result of this paper extends the admissible range of $\theta$ further. 

\begin{theorem}
\label{thm:main}
The sequence $(\alpha n^\theta)$ has Poissonian pair correlation for $\alpha>0$ and $0<\theta<77/208$. 
\end{theorem}

For comparison, we note that 
    \[
    \frac{77}{208} = 0.37019\dots \quad \text{and} \quad \frac{43}{117} = 0.36752\dots. 
    \]

Our approach differs from those in~\cite{LST25,RS24} in its initial reduction. Both earlier proofs use Fourier expansion to reduce the pair correlation problem to estimates for exponential sums. To estimate the resulting sums, Lutsko, Sourmelidis and Technau make repeated use of van der Corput's $B$-process, while Radziwi{\l}{\l} and Shubin employ amplification and the Bombieri--Iwaniec double large sieve to reduce the problem further to counting estimates. We instead begin by reducing pair correlation directly to counting lattice points in thin regions defined by differences of real powers. The main technical ingredient is a second-moment estimate for the corresponding lattice-point errors, obtained using Huxley's estimate for sums of the sawtooth function. We describe this reduction and state the key estimates in Section~\ref{sec:reduction}.

The range $0<\theta<1/2$ is natural for a result holding for every $\alpha>0$. Indeed, at $\theta=1/2$, the sequence $(\sqrt n)_{n\in\NN}$ does not have Poissonian pair correlation, since the perfect squares give rise to too many pairs with zero spacing. Elkies and McMullen~\cite{EM04} established that the gap distribution of this sequence is non-Poissonian. Nevertheless, El-Baz, Marklof and Vinogradov~\cite{EMV15} proved that Poissonian pair correlation holds after removing the terms indexed by perfect squares. 

Radziwi{\l}{\l} and Shubin~\cite{RS24} identify $\theta=2/5$ as a limitation of their approach. In contrast, our method has the potential to establish Poissonian pair correlation throughout the full range $0<\theta<1/2$. The restriction in our present result comes from the available estimates for the rounding errors arising in counting lattice points. We discuss two possible routes to overcoming this restriction: one through refinements of the sawtooth-sum estimates, discussed at the end of Section~\ref{sec:reduction}, and another through a sufficient condition formulated directly in terms of exponential sums associated with the boundary curves in Appendix~\ref{sec:criterion}. 

Beyond sequences of real powers, another notable example is provided by Lutsko and Technau~\cite{LT25}, who proved that the sequence $(\alpha(\log n)^A)_{n\in\NN}$ has Poissonian pair correlation for every $\alpha>0$ and $A>1$. In fact, they established Poissonian $k$-point correlations, the higher-order analogues of pair correlation, for every integer $k\geq2$, and, consequently, Poissonian nearest-neighbour spacings. For sequences of real powers, Lutsko and Technau~\cite{LT26} also established Poissonian $k$-point correlations for every $\alpha>0$ and integer $k\geq3$, provided $0<\theta<1/(k^2+k-1)$. 

The lattice-point framework developed here can be generalised to higher dimensions and combined with further analytic estimates to establish Poissonian $k$-point correlations for every $\alpha>0$ in the improved range
    \[
    0 < \theta \leq
    \begin{cases}
    \displaystyle\frac{1}{2k-1} & \text{if} \ 3\leq k\leq8, \\[8pt]
    \displaystyle\frac{4}{3k^{\frac{3}{2}}} & \text{if} \ k\geq9.
    \end{cases}
    \]
The details will be presented by the author in Part~II of this series.

\subsection*{Methodology of AI use}

Starting from the author's initial idea, ChatGPT (OpenAI, GPT-6) was used for exploratory mathematical discussions and to generate a preliminary draft. The author used this draft in writing the manuscript, with subsequent AI assistance for review of the arguments, bibliographic checks, language editing and proofreading.

\section*{Acknowledgements}

The author would like to thank Bryce Kerr, Kaisa Matom\"{a}ki and Igor Shparlinski for helpful discussions. The author is particularly grateful to Kaisa Matom\"{a}ki for suggesting a modification of the dyadic decomposition in Section~\ref{sec:counting} that considerably simplified the argument. 

The author is supported by the Research Council of Finland under grants 364214 and 370133. 

\section{Reduction to lattice point counting}
\label{sec:reduction}

Throughout the paper, $\alpha>0$ is fixed, and we suppress dependence on $\alpha$ in function notation and all constants. The range of $\theta$ is specified in each statement, and dependence on $\theta$ is retained where relevant. 

For $\theta>0$, define 
    \[
    \CR(s,N;\theta) \coloneqq \#\left\{1\leq m\neq n\leq N:\|\alpha(m^\theta-n^\theta)\|\leq\frac{s}{N}\right\}. 
    \]
We want to show that for any $s>0$, 
    \[
    \lim_{N\to\infty}\frac{\CR(s,N;\theta)}{N} = 2s. 
    \]
By symmetry, we may restrict the counting to $1\leq m<n\leq N$, for which the mean value theorem gives 
    \[
    \alpha(n^\theta-m^\theta) \geq \alpha\theta\min\{N^{\theta-1},1\} > \frac{s}{N}
    \]
for sufficiently large $N$. Consequently, there are no solutions with non-positive integers $r$ to the inequality 
    \[
    |\alpha(n^\theta-m^\theta)-r| \leq \frac{s}{N}. 
    \]
Moreover, since $s/N<1/2$ for sufficiently large $N$, the intervals around distinct integers are disjoint. This reduces the pair correlation problem to the counting problem 
    \[
    \CC(s,N;\theta) \coloneqq \sum_{r=1}^\infty\#\left\{1\leq m<n\leq N:|\alpha(n^\theta-m^\theta)-r|\leq\frac{s}{N}\right\}. 
    \]
We have $\CR(s,N;\theta)=2\CC(s,N;\theta)$ for sufficiently large $N$. It is convenient to work with half-open intervals 
    \[
    \CC^\circ(s,N;\theta) \coloneqq \sum_{r=1}^\infty\#\left\{1\leq m<n\leq N:r-\frac{s}{N}<\alpha(n^\theta-m^\theta)\leq r+\frac{s}{N}\right\}. 
    \]
It suffices to show that for any fixed $s>0$, 
    \begin{equation}
    \label{eq:reduction sufficient}
    \CC^\circ(s,N;\theta) = sN+o(N) \quad \text{as} \quad N\to\infty. 
    \end{equation}
Indeed, for any $\varepsilon\in(0,s)$ and sufficiently large $N$, we have 
    \[
    \CC^\circ(s-\varepsilon,N;\theta) \leq \CC(s,N;\theta) \leq \CC^\circ(s+\varepsilon,N;\theta). 
    \]
The desired pair correlation asymptotic then follows upon dividing by $N$, letting $N\to\infty$ and subsequently $\varepsilon\to0$. 

For $r\in\NN$, define the planar regions 
    \[
    \Omega_r(s,N;\theta) \coloneqq \left\{(x,y)\in\RR^2:0<x<y\leq N,\,r-\frac{s}{N}<\alpha(y^\theta-x^\theta)\leq r+\frac{s}{N}\right\}. 
    \]
These are thin regions lying between two nearby level curves of $y^\theta-x^\theta$. By construction, 
    \begin{equation}
    \label{eq:reduction lattice point counting}
    \CC^\circ(s,N;\theta) = \sum_{r=1}^\infty\#(\Omega_r(s,N;\theta)\cap\ZZ^2). 
    \end{equation}
Since $0<x<y\leq N$, we have $\alpha(y^\theta-x^\theta)<\alpha N^\theta$ so that $\Omega_r(s,N;\theta)$ is empty when $r\geq\alpha N^\theta+s/N$. That is, only levels $r$ satisfying
    \[
    r < \alpha N^\theta+\frac{s}{N}
    \]
can contribute to $\CC^\circ(s,N;\theta)$. 

For each $r\in\NN$, let $\CA_r(s,N;\theta)$ denote the area of the region $\Omega_r(s,N;\theta)$, and write 
    \[
    \CE_r(s,N;\theta) \coloneqq \#(\Omega_r(s,N;\theta)\cap\ZZ^2)-\CA_r(s,N;\theta). 
    \]
Define the (total) lattice-point discrepancy by 
    \begin{equation}
    \label{eq:Delta def}
    \Delta(s,N;\theta) \coloneqq \sum_{r=1}^\infty|\CE_r(s,N;\theta)|, 
    \end{equation}
which, by the triangle inequality, bounds the global discrepancy as 
    \begin{equation}
    \label{eq:reduction discrepancy bound}
    \left|\CC^\circ(s,N;\theta)-\sum_{r=1}^\infty \CA_r(s,N;\theta)\right| \leq \Delta(s,N;\theta). 
    \end{equation}

We first give a general sufficient condition for the Poissonian pair correlation problem for $(\alpha n^\theta)_{n\in\NN}$ in terms of the lattice-point discrepancy. 

\begin{proposition}[Lattice-point discrepancy criterion]
\label{prop:discrepancy criterion}
Let $\alpha,\theta>0$. Suppose that for some $\sigma,L\geq0$ and all sufficiently large $N$,
    \begin{equation}
    \label{eq:reduction discrepancy assumption}
    \Delta(s,N;\theta) \ll_\theta N^{\theta+\sigma}(\log(2N))^L+s, 
    \end{equation}
uniformly for $0<s<N/2$. Then the sequence $(\alpha n^\theta)_{n\in\NN}$ has Poissonian pair correlation whenever
    \[
    \theta<1-\sigma. 
    \]
\end{proposition}

The proof of the proposition is deferred to the next section, after evaluating the total area of the regions $\Omega_r(s,N;\theta)$. 

We now turn to the unconditional estimates. Define the second moment of the lattice-point error by 
    \begin{equation}
    \label{eq:second moment def}
    \CM_2(s,N;\theta) \coloneqq \sum_{r=1}^\infty|\CE_r(s,N;\theta)|^2.
    \end{equation}
For $0<s<N$, only $O(N^\theta)$ levels contribute, so the Cauchy--Schwarz inequality gives
    \begin{equation}
    \label{eq:reduction moment bound}
    \Delta(s,N;\theta)^2 \ll N^\theta\CM_2(s,N;\theta).
    \end{equation}
Thus, a suitable bound for $\CM_2(s,N;\theta)$ implies the required discrepancy estimate. The main technical result of this paper is the following second-moment estimate. 

Put
    \begin{equation}
    \label{eq:A B def}
    A \coloneqq \frac{131}{416} \quad \text{and} \quad B \coloneqq \frac{18627}{8320}. 
    \end{equation}

\begin{theorem}[Lattice-point second moment]
\label{thm:second moment}
Let $\alpha>0$, $0<\theta<1/2$ and $N\geq2$ be an integer. Then, uniformly for $0<s<N/2$, 
    \[
    \CM_2(s,N;\theta) \ll_\theta N^{\theta+4A}(\log(2N))^{2B}+\frac{s^2}{N^\theta}. 
    \]
\end{theorem}

By~\eqref{eq:reduction moment bound}, the second-moment estimate yields immediately the following bound for the lattice-point discrepancy. 

\begin{corollary}[Lattice-point discrepancy]
\label{cor:discrepancy}
Let $\alpha>0$, $0<\theta<1/2$ and $N\geq2$ be an integer. Then, uniformly for $0<s<N/2$, 
    \[
    \Delta(s,N;\theta) \ll_\theta N^{\theta+2A}(\log(2N))^B+s. 
    \]
\end{corollary}

This verifies the hypothesis of Proposition~\ref{prop:discrepancy criterion} with 
    \[
    \sigma = 2A = \frac{131}{208} \quad \text{and} \quad L = B. 
    \]
Consequently, the sequence $(\alpha n^\theta)_{n\in\NN}$ has Poissonian pair correlation whenever 
    \[
    \theta < 1-\sigma = 1-2A = \frac{77}{208}. 
    \]

The exponents $A$ and $B$ are
inherited from Huxley's estimate for sums of the sawtooth function, defined by 
    \[
    \psi(t) \coloneqq t-\lfloor t\rfloor-\frac{1}{2}.
    \]
This estimate is the key analytic input in our proof. We employ the following form of Huxley's estimate~\cite{H03}, which follows from~\cite[Theorem~6.17]{B20}.\footnote{In the referenced result, the sum is taken over a dyadic interval $(N,2N]$, but the relevant scale in the derivative conditions is the length of the interval. Our formulation follows by an elementary argument: splitting the summation into residue classes modulo a sufficiently large fixed integer and making suitable changes of variables, we obtain sums over dyadic intervals $(J,2J]$, up to $O(1)$ endpoint terms. The modulus can be chosen in terms of the implied constants to normalise the derivative lower bounds with a parameter $T'\asymp T$ satisfying $T'\geq J$.}

\begin{theorem}[Huxley's estimate for sawtooth sums]
\label{thm:Huxley}
Let $k\geq5$ be an integer and $a,b$ be real numbers such that $L\coloneqq b-a\geq2$. Suppose $f\in C^k([a,b])$ satisfies 
    \[
    |f^{(j)}(x)| \asymp \frac{T}{L^j}
    \]
for some real number $T\gg L$, uniformly for $x\in[a,b]$ and $j=0,1,\dots,k$. Then 
    \begin{equation}
    \label{eq:reduction Huxley}
    \sum_{a<n\leq b}\psi(f(n)) \ll (LT)^A(\log(2+LT))^B, 
    \end{equation}
where $A$ and $B$ are defined as in~\eqref{eq:A B def}. 
\end{theorem}

Huxley's theorem provides an upper bound for the cumulative rounding errors arising when counting lattice points in regions between two smooth curves. Indeed, for $a\leq b$, the number of integers in $(a,b]$ is given exactly by 
    \begin{equation}
    \label{eq:counting by sawtooth}
    \lfloor b\rfloor-\lfloor a\rfloor = b-a+\psi(a)-\psi(b). 
    \end{equation}
Thus, counting lattice points along integer vertical (resp. horizontal) lines amounts to summing the lengths of the corresponding vertical (resp. horizontal) sections, together with the rounding errors expressed in terms of the sawtooth function. Huxley's estimate controls the latter, while the former can be approximated by the area of the region. 

The exponents in Theorem~\ref{thm:second moment} are determined by those in Huxley's estimate. Thus, any improvement of this estimate for the functions arising in our proof would sharpen the second-moment and discrepancy bounds. In particular, if~\eqref{eq:reduction Huxley} holds with $A=1/4$ and some $B\geq0$ for these functions, then our method yields Poissonian pair correlation for $(\alpha n^\theta)$ throughout $0<\theta<1/2$. An alternative route to this range is given in Appendix~\ref{sec:criterion}, where we formulate a sufficient condition based on conjectural square-root cancellation for exponential sums along the boundary curves, averaged over both the integer levels $r$ and the frequencies $h$. 

Further improvements may be obtained by incorporating the refinements of the Bombieri--Iwaniec method underlying Huxley's work, developed in the preprints of Li and Yang~\cite{LY23+} and, more recently, Cen, Gao, Zhang and Zhang~\cite{CGZZ26+}. Although their estimates do not directly provide a replacement for Huxley's exponent, they are relevant to the sawtooth sums arising in our proof. We do not pursue these refinements here, instead retaining the more transparent argument based on Huxley's estimate. 

Further improvements of the range of $\theta$ in Theorem~\ref{thm:main}, building on our lattice-point approach with substantial additional analytic input, are the subject of forthcoming joint work of Andrei Shubin and the author.

\section{Total area of power-difference regions}

We begin by evaluating the total area of the regions $\Omega_r(s,N;\theta)$, which serves as an approximation to the lattice-point count in~\eqref{eq:reduction lattice point counting}. 

\begin{lemma}[Total area]
\label{lem:total area}
Let $\alpha>0$, $0<\theta<1$ and $N\geq2$. Then, uniformly for $0<s<N/2$, 
    \[
    \sum_{r=1}^\infty\CA_r(s,N;\theta) = sN+O_\theta(sN^{1-\theta}). 
    \]
\end{lemma}

\begin{proof}
Writing $\delta\coloneqq s/N$, we express the area as a double integral
    \[
    \CA_r(s,N;\theta) = \int_0^N\int_0^y\1_{(r-\delta,r+\delta]}\left(\alpha(y^\theta-x^\theta)\right)\,dx\,dy. 
    \]
Making the change of variables $t=\alpha(y^\theta-x^\theta)$ and interchanging the integrals, we obtain 
    \[
    \CA_r(s,N;\theta) = \frac{1}{\alpha\theta}\int_0^N\int_{\substack{0<t<\alpha y^\theta\\r-\delta<t\leq r+\delta}}\left(y^\theta-\frac{t}{\alpha}\right)^{\frac{1-\theta}{\theta}}\,dt\,dy = \int_{r-\delta}^{r+\delta}\rho_N(t)\,dt, 
    \]
where 
    \[
    \rho_N(t) \coloneqq \frac{1}{\alpha\theta}\int_0^N\max\left\{y^\theta-\frac{t}{\alpha},0\right\}^{\frac{1-\theta}{\theta}}\,dy \quad \text{for} \quad t\geq0. 
    \]
The function $\rho_N(t)$ is non-negative and decreasing in $t$. Moreover, it satisfies 
    \[
    \rho_N(0) = \frac{N^{2-\theta}}{\alpha\theta(2-\theta)} \quad \text{and} \quad \int_0^\infty \rho_N(t)\,dt = \frac{N^2}{2}. 
    \]
Now we have 
    \[
    \sum_{r=1}^\infty \CA_r(s,N;\theta) = \int_{-\delta}^\delta\sum_{r=1}^\infty\rho_N(r+u)\,du. 
    \]
For $|u|<1/2$, by monotonicity, 
    \[
    \sum_{r=1}^\infty\rho_N(r+u) = \int_0^\infty\rho_N(t)\,dt+O(\rho_N(0)) = \frac{N^2}{2}+O_\theta(N^{2-\theta}). 
    \]
Hence, for $\delta=s/N<1/2$, 
    \[
    \int_{-\delta}^\delta\sum_{r=1}^\infty\rho_N(r+u)\,du = \delta N^2+O_\theta(\delta N^{2-\theta}) = sN+O_\theta(sN^{1-\theta}). 
    \qedhere
    \]
\end{proof}

The preceding lemma identifies the main term in the lattice-point count. Together with~\eqref{eq:reduction discrepancy bound} and the definition~\eqref{eq:Delta def} of $\Delta(s,N;\theta)$, it gives 
    \begin{equation}
    \label{eq:area counting bound}
    |\CC^\circ(s,N;\theta)-sN| \leq \Delta(s,N;\theta)+O_\theta(sN^{1-\theta}), 
    \end{equation}
uniformly for $0<s<N/2$. Thus, the Poissonian pair correlation problem reduces to controlling the lattice-point discrepancy, as made precise by the following proof. 

\begin{proof}[Proof of Proposition~\ref{prop:discrepancy criterion}]
Suppose $\theta<1-\sigma$. Then~\eqref{eq:area counting bound} and the assumption~\eqref{eq:reduction discrepancy assumption} give 
    \[
    \CC^\circ(s,N;\theta)-sN \ll_\theta N^{\theta+\sigma}(\log(2N))^L+sN^{1-\theta}. 
    \]
For every fixed $s>0$, the right-hand side is $o(N)$ as $N\to\infty$. This is precisely~\eqref{eq:reduction sufficient} and, by the reduction in Section~\ref{sec:reduction}, establishes Poissonian pair correlation for the sequence $(\alpha n^\theta)_{n\in\NN}$. 
\end{proof}

We have now proved Proposition~\ref{prop:discrepancy criterion}. As discussed in Section~\ref{sec:reduction}, this shows that Corollary~\ref{cor:discrepancy} implies Theorem~\ref{thm:main}. It therefore remains to establish the second-moment estimate in Theorem~\ref{thm:second moment}, from which the corollary follows. The remainder of the main text is devoted to this proof. 

\section{Counting lattice points along vertical sections}
\label{sec:counting}

We now turn to the proof of Theorem~\ref{thm:second moment}. We begin by counting the lattice points in each region $\Omega_r(s,N;\theta)$ along the vertical lines $x=n$ for positive integers $n\leq N$. This provides a convenient way to express the lattice-point count in terms of the boundary curves of the regions. 

Fix $\theta\in(0,1/2)$ and write $\delta\coloneqq s/N$. For $x\geq0$ and $u>0$, define 
    \[
    F_u(x) \coloneqq \left(x^\theta+\frac{u}{\alpha}\right)^{\frac{1}{\theta}}. 
    \]
Then, for each $r\in\NN$, $\Omega_r(s,N;\theta)$ is the region between the curves $y=F_{r-\delta}(x)$ (exclusive) and $y=F_{r+\delta}(x)$ (inclusive), subject to $0<x<y\leq N$. 

More precisely, put 
    \[
    a_r(x) \coloneqq \min\{N,F_{r-\delta}(x)\} \quad \text{and} \quad b_r(x) \coloneqq \min\{N,F_{r+\delta}(x)\}, 
    \]
and define 
    \[
    \ell_r(x) \coloneqq b_r(x)-a_r(x), 
    \]
which is the length of the vertical section of $\Omega_r(s,N;\theta)$ at $x$. It follows that 
    \begin{equation}
    \label{eq:counting area integral}
    \CA_r(s,N;\theta) = \int_0^N\ell_r(x)\,dx. 
    \end{equation}
On the other hand, the number of lattice points in $\Omega_r(s,N;\theta)$ on the vertical line $x=n$ is exactly 
    \[
    \lfloor b_r(n)\rfloor-\lfloor a_r(n)\rfloor = \ell_r(n)+\psi(a_r(n))-\psi(b_r(n)), 
    \]
by~\eqref{eq:counting by sawtooth}. Summing over $n\leq N$ gives 
    \begin{equation}
    \label{eq:counting Omega sawtooth}
    \#(\Omega_r(s,N;\theta)\cap\ZZ^2) = \sum_{n\leq N}\ell_r(n)+\sum_{n\leq N}\big(\psi(a_r(n))-\psi(b_r(n))\big). 
    \end{equation}
Recalling the definition~\eqref{eq:second moment def} and the fact that only $r<\alpha N^\theta+\delta$ contribute, by~\eqref{eq:counting area integral} and~\eqref{eq:counting Omega sawtooth}, we have 
    \begin{align}
    \notag
    \CM_2(s,N;\theta) &= \sum_{r<\alpha N^\theta+\delta}\left|\sum_{n\leq N}\ell_r(n)-\int_0^N\ell_r(x)\,dx+\sum_{n\leq N}\big(\psi(a_r(n))-\psi(b_r(n))\big)\right|^2 \\
    \label{eq:counting second moment error split}
    &\leq 2\sum_{r<\alpha N^\theta+\delta}\left|\sum_{n\leq N}\ell_r(n)-\int_0^N\ell_r(x)\,dx\right|^2+2\sum_{r<\alpha N^\theta+\delta}\left|\sum_{n\leq N}\big(\psi(a_r(n))-\psi(b_r(n))\big)\right|^2. 
    \end{align}

At this stage, we have reduced the problem to estimating two types of errors: the difference between the sum of the vertical section lengths and the corresponding area, and the rounding errors arising from counting integer points on these sections. The former is straightforward to estimate. Fix $r<\alpha N^\theta+\delta$. Let $x_0$ be a point where $\ell_r(x)$ attains its maximum. By construction, $\ell_r(x)$ is non-negative on $[0,N]$, increasing on $[0,x_0]$ and decreasing on $[x_0,N]$. It follows that 
    \begin{align*}
    \left|\sum_{n\leq N}\ell_r(n)-\int_0^N\ell_r(x)\,dx\right| &\leq \sum_{n\leq N}\int_{n-1}^n|\ell_r(n)-\ell_r(x)|\,dx \\
    &\leq \sum_{n\leq N}\left(\max_{n-1\leq x\leq n}\ell_r(x)-\min_{n-1\leq x\leq n}\ell_r(x)\right) \\
    &\leq 2\ell_r(x_0). 
    \end{align*}
Moreover, since 
    \[
    b_r(x)^\theta-a_r(x)^\theta \leq F_{r+\delta}(x)^\theta-F_{r-\delta}(x)^\theta = \frac{2\delta}{\alpha}, 
    \]
the mean value theorem gives 
    \[
    \ell_r(x) \leq \frac{b_r(x)^\theta-a_r(x)^\theta}{\theta N^{\theta-1}} \ll_\theta \delta N^{1-\theta}. 
    \]
Consequently, for any $r<\alpha N^\theta+\delta$, 
    \[
    \left|\sum_{n\leq N}\ell_r(n)-\int_0^N\ell_r(x)\,dx\right|^2 \ll_\theta \delta^2N^{2-2\theta}. 
    \]
Since $\alpha N^\theta+\delta=O(N^\theta)$, summing over $r$ yields 
    \[
    \sum_{r<\alpha N^\theta+\delta}\left|\sum_{n\leq N}\ell_r(n)-\int_0^N\ell_r(x)\,dx\right|^2 \ll_\theta \delta^2N^{2-\theta} = \frac{s^2}{N^\theta}. 
    \]
Therefore, by~\eqref{eq:counting second moment error split}, 
    \begin{equation}
    \label{eq:counting intermediate}
    \CM_2(s,N;\theta) \leq 2\sum_{r<\alpha N^\theta+\delta}\left|\sum_{n\leq N}\big(\psi(a_r(n))-\psi(b_r(n))\big)\right|^2+O_\theta\left(\frac{s^2}{N^\theta}\right). 
    \end{equation}
Here and in subsequent estimates, we retain the explicit factors of $2$ in the first term arising from applications of $|a+b|^2\leq2|a|^2+2|b|^2$, although they are harmless. 

It remains to estimate the second moment of the sawtooth sums on the right-hand side of~\eqref{eq:counting intermediate}. To prepare for the application of Huxley's estimate, we first remove the truncation at $y=N$ and then decompose the resulting sums into dyadic intervals. 

Since the functions $a_r$ and $b_r$ may have points of non-differentiability, we aim to replace them with the smooth curves $F_{r-\delta}$ and $F_{r+\delta}$, respectively. When both curves lie at or below $y=N$, we have $a_r(x)=F_{r-\delta}(x)$ and $b_r(x)=F_{r+\delta}(x)$. When both lie at or above $y=N$, we have $a_r(x)=b_r(x)=N$, so the corresponding sawtooth difference vanishes. It therefore remains to account for the case 
    \[
    F_{r-\delta}(x)<N<F_{r+\delta}(x), 
    \]
which is equivalent to 
    \begin{equation}
    \label{eq:rounding error remove truncation}
    \left|\alpha(N^\theta-x^\theta)-r\right| < \delta. 
    \end{equation}
Since
    \[
    \left|\frac{d}{dx}\alpha(N^\theta-x^\theta)\right| = \alpha\theta x^{\theta-1} \geq \alpha\theta N^{\theta-1}
    \]
for $1\leq x\leq N$, the mean value theorem implies that any two points $x_1,x_2$ satisfying~\eqref{eq:rounding error remove truncation} must have
    \[
    |x_1-x_2| < \frac{2\delta}{\alpha\theta N^{\theta-1}} = \frac{2s}{\alpha\theta N^\theta}.
    \]
Consequently, there are $O_\theta(1+s/N^\theta)$ integers for which~\eqref{eq:rounding error remove truncation} is satisfied. It follows that 
    \[
    \sum_{n\leq N}\big(\psi(a_r(n))-\psi(b_r(n))\big) = \sum_{\substack{n\leq N\\F_{r+\delta}(n)\leq N}}\big(\psi(F_{r-\delta}(n))-\psi(F_{r+\delta}(n))\big)+O_\theta\left(1+\frac{s}{N^\theta}\right). 
    \]
Note that $F_{r+\delta}(n)\leq N$ implies $r<\alpha N^\theta-\delta$. For $1\leq r<\alpha N^\theta-\delta$, define
    \[
    X_r \coloneqq \left(N^\theta-\frac{r+\delta}{\alpha}\right)^{1/\theta} 
    \]
so that $0<X_r<N$, and $F_{r+\delta}(m)\leq N$ if and only if $m\leq X_r$. Recalling~\eqref{eq:counting intermediate}, we thus obtain 
    \[
    \CM_2(s,N;\theta) \leq 4\sum_{r<\alpha N^\theta-\delta}\left|\sum_{n\leq X_r}\big(\psi(F_{r-\delta}(n))-\psi(F_{r+\delta}(n))\big)\right|^2+O_\theta\left(N^\theta+\frac{s^2}{N^\theta}\right). 
    \]
Separating the two sawtooth sums, we obtain 
    \[
    \CM_2(s,N;\theta) \leq 8\sum_{r<\alpha N^\theta-\delta}\sum_{u=r\pm\delta}\left|\sum_{n\leq X_r}\psi(F_u(n))\right|^2+O_\theta\left(N^\theta+\frac{s^2}{N^\theta}\right). 
    \]
Lastly, for each $r<\alpha N^\theta-\delta$, we decompose the interval $(0,X_r]$ into dyadic ranges. By the triangle inequality, 
    \begin{equation}
    \label{eq:counting final}
    \CM_2(s,N;\theta) \leq 8\sum_{r<\alpha N^\theta-\delta}\sum_{u=r\pm\delta}\left(\sum_{\substack{j\geq1\\M=X_r/2^j\geq1/2}}\left|\sum_{M<m\leq2M}\psi(F_u(m))\right|\right)^2+O_\theta\left(N^\theta+\frac{s^2}{N^\theta}\right). 
    \end{equation}

\section{Large levels via translation}

The curves $F_u(x)$ do not directly satisfy the hypotheses of Theorem~\ref{thm:Huxley}, and different treatments are needed depending on the size of $u$ relative to $M^\theta$. We therefore distinguish between large and small levels, beginning with the former. The key idea is that, after a suitable vertical translation by an integer, $F_u$ satisfies the required derivative conditions whenever $u\geq\kappa M^\theta$, where $\kappa>0$ is an arbitrary fixed constant. 

\begin{lemma}[Large-level contribution]
\label{lem:large}
Let $0<\theta<1/2$, $\kappa>0$, $M\geq2$ and $u\geq\kappa M^\theta$. Then 
    \[
    \sum_{M<m\leq2M}\psi(F_u(m)) \ll_{\theta,\kappa} \left(u^{\frac{1}{\theta}-1}M^{1+\theta}\right)^A\left(\log(2+u^{\frac{1}{\theta}-1}M^{1+\theta})\right)^B.
    \]
\end{lemma}

\begin{proof}
Put 
    \[
    v \coloneqq \frac{u}{\alpha x^\theta}. 
    \]
Then 
    \[
    F_u(x) = x(1+v)^{\frac{1}{\theta}} \quad \text{and} \quad F_u'(x) = (1+v)^{\frac{1}{\theta}-1}. 
    \]
More generally, for every fixed $j\geq1$, repeated differentiation gives 
    \begin{equation}
    \label{eq:large F differentiation formula}
    F_u^{(j)}(x) = (-1)^{j-1}x^{1-j}(1+v)^{\frac{1}{\theta}-j}P_{j-1}(v), 
    \end{equation}
where $P_0(v)\coloneqq1$ and 
    \begin{equation}
    \label{eq:large P_j recurrence}
    P_j(v) \coloneqq (j-1+j(1-\theta)v)P_{j-1}(v)+\theta v(1+v)P_{j-1}'(v). 
    \end{equation}
Since $0<\theta<1/2$, it follows that $P_j$ is a polynomial of degree $j$ of the form 
    \begin{equation}
    \label{eq:large P_j polynomial form}
    P_j(v) = \sum_{i=0}^ja_{j,i}v^i, 
    \end{equation}
where $0\leq a_{j,i}\ll_j1$ for $i=0,1,\dots,j$, and $a_{j,j}=(1-\theta)\cdots(j-\theta)\asymp_j1$. Thus, 
    \[
    P_{j-1}(v) \asymp_{j,v_0} (1+v)^{j-1}, 
    \]
whenever $v\geq v_0$ for some fixed $v_0>0$. It follows that 
    \[
    |F_u^{(j)}(x)| \asymp_{j,v_0} x^{1-j}(1+v)^{\frac{1}{\theta}-1} = x^{\theta-j}\left(x^\theta+\frac{u}{\alpha}\right)^{\frac{1}{\theta}-1}. 
    \]
Since $u\geq\kappa M^\theta$, we have $x^\theta+u/\alpha\asymp_\kappa u$ for $x\in[M,2M]$. Consequently, for each $j\geq1$, uniformly for $x\in[M,2M]$, we have 
    \begin{equation}
    \label{eq:large levels F derivative order}
    |F_u^{(j)}(x)| \asymp_{\theta,\kappa,j} u^{\frac{1}{\theta}-1}M^{\theta-j} \asymp_{\theta,\kappa} \frac{T}{M^j}, 
    \end{equation}
where 
    \[
    T \coloneqq \max\{M,u^{\frac{1}{\theta}-1}M^\theta\}. 
    \]
In particular, we have $T\geq M$. 

For $j=0$, however, $F_u(x)\asymp_{\theta,\kappa}u^{1/\theta}$, which is not necessarily comparable to $T$. We resolve this by translating $F_u$ by a suitable integer, using the periodicity of the sawtooth function. Put 
    \[
    \ell \coloneqq \lfloor F_u(M)-T\rfloor \quad \text{and} \quad \tilde F_u(x) \coloneqq F_u(x)-\ell. 
    \]
Since $\ell$ is an integer independent of $x$, the periodicity of $\psi$ gives 
    \begin{equation}
    \label{eq:large levels sawtooth unchanged}
    \psi(\tilde F_u(x)) = \psi(F_u(x)). 
    \end{equation}
Moreover, for every fixed $j\geq1$, 
    \begin{equation}
    \label{eq:large levels derivatives unchanged}
    \tilde F_u^{(j)}(x) = F_u^{(j)}(x). 
    \end{equation}
That is, both the sawtooth values and the derivatives of positive orders remain unchanged. 

Since $F_u(x)$ is increasing in $x$, for every $x\in[M,2M]$, we have
    \[
    \tilde F_u(x) \geq \tilde F_u(M) \geq T. 
    \]
For the upper bound, by the definitions of $\ell$ and $\tilde F_u$, 
    \[
    \tilde F_u(x) \leq F_u(x)-F_u(M)+T+1. 
    \]
Applying the mean value theorem to $F_u(x)-F_u(M)$ and using the derivative estimate~\eqref{eq:large levels F derivative order} with $j=1$, we obtain 
    \[
    \tilde F_u(x) \ll_{\theta,\kappa} T. 
    \]
Combining these bounds with~\eqref{eq:large levels F derivative order} and~\eqref{eq:large levels derivatives unchanged}, we conclude that, for each $j\geq0$, uniformly for $x\in[M,2M]$, 
    \[
    |\tilde F_u^{(j)}(x)| \asymp_{\theta,\kappa,j} \frac{T}{M^j}. 
    \]

Applying Theorem~\ref{thm:Huxley} to $\tilde F_u$ and using~\eqref{eq:large levels sawtooth unchanged}, we obtain 
    \[
    \sum_{M<m\leq2M}\psi(F_u(m)) \ll_{\theta,\kappa} (MT)^A(\log(2+MT))^B. 
    \]
The claim follows since $T\asymp_{\theta,\kappa}u^{1/\theta-1}M^\theta$. 
\end{proof}

\section{Small levels via inversion}

When $u$ is small relative to $M^\theta$, the higher derivatives of $F_u$ are too small for a direct application of Huxley's estimate. We overcome this difficulty by relating the original sawtooth sum to another involving an inverse function. 

Define $\varphi_u$ for $x\geq0$ by 
    \[
    \varphi_u(x) \coloneqq F_u(x)-x. 
    \]
By the periodicity of $\psi$, 
    \begin{equation}
    \label{eq:small sawtooth same}
    \psi(F_u(m)) = \psi(\varphi_u(m)). 
    \end{equation}
Since $\varphi_u$ is continuous, strictly increasing and unbounded on $[0,\infty)$, we denote its inverse on $[\varphi_u(0),\infty)$ by $\Phi_u$, so that 
    \[
    \Phi_u(\varphi_u(x)) = x. 
    \]

The purpose of introducing these functions can be illustrated through the following counting problem. By~\eqref{eq:small sawtooth same}, the sawtooth sum associated with $F_u$ coincides with that associated with $\varphi_u$. The latter arises from the lattice point count 
    \[
    \#\{(m,n)\in\ZZ^2:M<m\leq 2M,\,1\leq n\leq \varphi_u(m)\}. 
    \]
Counting along vertical sections gives 
    \[
    \sum_{M<m\leq2M}\lfloor\varphi_u(m)\rfloor, 
    \]
while counting along horizontal sections gives 
    \[
    (\lfloor2M\rfloor-\lfloor M\rfloor)\lfloor P\rfloor+\sum_{P<n\leq Q}(\lfloor2M\rfloor+1-\lceil\Phi_u(n)\rceil), 
    \]
where $P\coloneqq\varphi_u(M)$ and $Q\coloneqq\varphi_u(2M)$. Equating these two expressions and using the sawtooth identities 
    \begin{equation}
    \label{eq:small sawtooth identities}
    \lfloor t\rfloor = t-\psi(t)-\frac{1}{2} \quad \text{and} \quad \lceil t\rceil = t+\psi(-t)+\frac{1}{2}, 
    \end{equation}
we can relate the sawtooth sum associated with $\varphi_u$ to that associated with $-\Phi_u$. Carrying out this reduction and applying Huxley's estimate to $-\Phi_u$, we obtain the following estimate. 

\begin{lemma}[Small-level contribution]
\label{lem:small}
Let $0<\theta<1/2$. Then there exists $c=c(\theta)>0$ such that for any $M\geq2$ and $0<u<cM^\theta$, 
    \[
    \sum_{M<m\leq2M}\psi(F_u(m)) \ll_\theta \left(uM^{2-\theta}\right)^A(\log(2M))^B+\frac{M^\theta}{u}.
    \]
\end{lemma}

\begin{proof}
Equating the two counting expressions above and using~\eqref{eq:small sawtooth identities}, we obtain 
    \begin{align}
    \label{eq:small counting identity}
    \sum_{M<m\leq2M}\psi(\varphi_u(m)) &= \sum_{P<n\leq Q}\psi(-\Phi_u(n))+\sum_{M<m\leq2M}\varphi_u(m)-\sum_{P<n\leq Q}(2M-\Phi_u(n)) \\
    \notag
    &\quad -MP+M\psi(P)-P\psi(M)+Q\psi(2M) \\
    \notag
    &\quad +\psi(M)\psi(P)-\psi(2M)\psi(Q). 
    \end{align}
Since $\varphi_u'$ is positive and decreasing, the Euler--Maclaurin formula gives 
    \[
    \sum_{M<m\leq2M}\varphi_u(m) = \int_M^{2M}\varphi_u(x)\,dx+P\psi(M)-Q\psi(2M)+O(\varphi_u'(M)). 
    \]
Similarly, since $\Phi_u'$ is positive and increasing, and $\Phi_u(P)=M$ and $\Phi_u(Q)=2M$, we have 
    \[
    \sum_{P<n\leq Q}(2M-\Phi_u(n)) = \int_P^Q(2M-\Phi_u(y))\,dy+M\psi(P)+O(\Phi_u'(Q)). 
    \]
Moreover, computing the area under the curve $\varphi_u$ over $[M,2M]$ by integration along vertical and horizontal sections, respectively, gives 
    \[
    \int_M^{2M}\varphi_u(x)\,dx = MP+\int_P^Q(2M-\Phi_u(y))\,dy. 
    \]
Substituting these expressions into~\eqref{eq:small counting identity}, we find that most terms cancel, giving 
    \[
    \sum_{M<m\leq2M}\psi(\varphi_u(m)) = \sum_{P<n\leq Q}\psi(-\Phi_u(n))+\psi(M)\psi(P)-\psi(2M)\psi(Q)+O\big(\varphi_u'(M)+\Phi_u'(Q)\big). 
    \]
Since $|\psi(t)|\leq1/2$, we obtain 
    \begin{equation}
    \label{eq:small counting bound}
    \sum_{M<m\leq2M}\psi(\varphi_u(m)) = \sum_{P<n\leq Q}\psi(-\Phi_u(n))+O\big(1+\varphi_u'(M)+\Phi_u'(Q)\big). 
    \end{equation}
It remains to estimate the derivatives of $\varphi_u$ and $\Phi_u$. 

For $u\leq\alpha x^\theta/2$, the Taylor expansion gives 
    \begin{equation}
    \label{eq:small phi_u Taylor expansion}
    \varphi_u(x) = \frac{u}{\alpha\theta}x^{1-\theta}+O_\theta\left(u^2x^{1-2\theta}\right) = \frac{u}{\alpha\theta}x^{1-\theta}\left(1+O_\theta\left(\frac{u}{x^\theta}\right)\right). 
    \end{equation}
Consequently, we choose $c=c(\theta)>0$ sufficiently small so that $u\leq cM^\theta$ implies 
    \[
    \varphi_u(x) \asymp_\theta uM^{1-\theta} \eqqcolon H, 
    \]
uniformly for $x\in[M,2M]$. Recall the definitions of $v$ and $P_j$ from the proof of Lemma~\ref{lem:large}. By choosing $c\leq\alpha/2$, we have $v\leq1/2$ uniformly for $x\in[M,2M]$. For the first derivative,~\eqref{eq:large F differentiation formula} with $j=1$ gives 
    \begin{equation}
    \label{eq:small first derivative}
    \varphi_u'(x) = F_u'(x)-1 = (1+v)^{\frac{1}{\theta}-1}-1 \asymp_\theta v \asymp \frac{u}{M^\theta} = \frac{H}{M}, 
    \end{equation}
uniformly for $x\in[M,2M]$. Recall also~\eqref{eq:large P_j polynomial form}. It follows from~\eqref{eq:large P_j recurrence} that, for $j\geq1$, 
    \[
    a_{j,0} = 0 \quad \text{and} \quad a_{j,1} = (1-\theta)\prod_{i=1}^{j-1}(i+\theta) \asymp_j 1. 
    \]
Together with $0\leq a_{j,i}\ll_j1$ for $i=2,\dots,j$, this yields, for $j\geq2$ and $0<v\leq1/2$, 
    \[
    P_{j-1}(v) \asymp_j v. 
    \]
Using this and~\eqref{eq:large F differentiation formula}, we obtain 
    \[
    |\varphi_u^{(j)}(x)| = |F_u^{(j)}(x)| \asymp_{\theta,j} vM^{1-j} \asymp \frac{H}{M^j}. 
    \]
Combining these estimates, we conclude that for every fixed $j\geq0$, uniformly for $x\in[M,2M]$, 
    \[
    |\varphi_u^{(j)}(x)| \asymp_{\theta,j} \frac{H}{M^j}. 
    \]
Lastly, fix $k=5$. The expansion~\eqref{eq:small phi_u Taylor expansion}, together with its differentiated forms, shows that $\varphi_u(Mt)/H$ converges in $C^5$ on a fixed neighbourhood of $[1,2]$ to $t^{1-\theta}/(\alpha\theta)$ as $u/M^\theta\to0$. Since the derivative of the limiting function is positive, the inverse functions converge in $C^5$ on a common positive compact interval containing the relevant ranges. The limiting inverse is $(\alpha\theta z)^{1/(1-\theta)}$, whose derivatives of orders $0,1,\dots,5$ do not vanish there because $1<1/(1-\theta)<2$. Thus, after decreasing $c$ if necessary, rescaling gives
    \begin{equation}
    \label{eq:small Phi_u derivatives}
    |\Phi_u^{(j)}(y)| \asymp_{\theta,k} \frac{M}{H^j}, 
    \end{equation}
where $j=0,1,\dots,k$, uniformly for $y\in[P,Q]$. In particular, we have $M\geq cM>uM^{1-\theta}=H$, provided $c\leq1$. 

If $Q-P<2$, then the sawtooth sum associated with $-\Phi_u$ is $O(1)$, since $|\psi(t)|\leq1/2$. The mean value theorem and~\eqref{eq:small first derivative} yield $Q-P \asymp_\theta H$. For $Q-P\geq2$, applying Theorem~\ref{thm:Huxley} with $f=-\Phi_u$ and $k=5$ gives 
    \begin{align*}
    \sum_{P<n\leq Q}\psi(-\Phi_u(n)) &\ll_\theta \big((Q-P)M\big)^A\big(\log(2+(Q-P)M)\big)^B \\
    &\ll_\theta (HM)^A(\log(2+HM))^B. 
    \end{align*}
Combining these estimates with~\eqref{eq:small counting bound}, and using~\eqref{eq:small first derivative} and~\eqref{eq:small Phi_u derivatives} with $j=1$, we obtain 
    \[
    \sum_{M<m\leq2M}\psi(\varphi_u(m)) \ll_\theta (HM)^A(\log(2+HM))^B+\frac{H}{M}+\frac{M}{H}. 
    \]
The claim follows from $H=uM^{1-\theta}<M$ and~\eqref{eq:small sawtooth same}. 
\end{proof}

We now combine the estimates for large and small levels. Recall that $r<\alpha N^\theta-\delta$ and $u=r\pm\delta$. It follows that 
    \[
    \frac{1}{2} < u < \alpha N^\theta. 
    \]
Let $c=c(\theta)>0$ be the constant in Lemma~\ref{lem:small}. For any $M\in[2,N]$ and $u\geq cM^\theta$, Lemma~\ref{lem:large} with $\kappa=c$ yields 
    \begin{align*}
    \sum_{M<m\leq2M}\psi(F_u(m)) &\ll_\theta \left(u^{\frac{1}{\theta}-1}M^{1+\theta}\right)^A\left(\log(2+u^{\frac{1}{\theta}-1}M^{1+\theta})\right)^B \\
    &\ll_\theta (MN)^A(\log(2N))^B. 
    \end{align*}
On the other hand, for $u<cM^\theta$, Lemma~\ref{lem:small} gives 
    \begin{align*}
    \sum_{M<m\leq2M}\psi(F_u(m)) &\ll_\theta \left(uM^{2-\theta}\right)^A(\log(2M))^B+\frac{M^\theta}{u} \\
    &\ll (MN)^A(\log(2N))^B, 
    \end{align*}
noting that $M^\theta/u\ll M^{2A}\ll(MN)^A$ since $\theta<1/2\leq2A$. Combining these two estimates, we conclude that 
    \[
    \sum_{M<m\leq2M}\psi(F_u(m)) \ll_\theta (MN)^A(\log(2N))^B, 
    \]
uniformly for $r<\alpha N^\theta-\delta$, $u=r\pm\delta$ and $M\in[2,N]$. 

Summing over $M=X_r/2^j\geq1/2$, noting that the contribution from $M\in[1/2,2)$ is $O(1)$ since $|\psi(t)|\leq1/2$, we obtain 
    \begin{align*}
    \sum_{\substack{j\geq1\\M=X_r/2^j\geq1/2}}\left|\sum_{M<m\leq2M}\psi(F_u(m))\right| &\ll_\theta N^A(\log(2N))^B\sum_{j\geq1}\left(\frac{X_r}{2^j}\right)^A \\
    &\ll (NX_r)^A(\log(2N))^B \\
    &\leq N^{2A}(\log(2N))^B, 
    \end{align*}
uniformly for $r<\alpha N^\theta-\delta$ and $u=r\pm\delta$. Finally, squaring and summing over $O(N^\theta)$ levels, we find by~\eqref{eq:counting final} that 
    \[
    \CM_2(s,N;\theta) \ll_\theta N^{\theta+4A}(\log(2N))^{2B}+\frac{s^2}{N^\theta}. 
    \]
This completes the proof of Theorem~\ref{thm:second moment}. 

\appendix
\section{An exponential-sum criterion}
\label{sec:criterion}

We record another sufficient condition for the sequence $(\alpha n^\theta)_{n\in\NN}$ to have Poissonian pair correlation, formulated directly in terms of exponential sums associated with the boundary curves. Recall that for $x\geq0$ and $u>0$, 
    \[
    F_u(x) = \left(x^\theta+\frac{u}{\alpha}\right)^{\frac{1}{\theta}}. 
    \]
For $\delta\in(-1/2,1/2)$ and $1\leq r<\alpha N^\theta-|\delta|$, we have $F_{r+|\delta|}(x)\leq N$ if and only if 
    \[
    x \leq X_r \coloneqq \left(N^\theta-\frac{r+|\delta|}{\alpha}\right)^{\frac{1}{\theta}}. 
    \]
For $h\in\NN$, define 
    \[
    \CS_{h,\delta}(r) \coloneqq \sum_{n\leq X_r}e(hF_{r+\delta}(n)), 
    \]
where $e(t)\coloneqq e^{2\pi it}$. 

\begin{proposition}[Exponential-sum criterion]
\label{prop:exponential-sum criterion}
Let $\alpha,\theta>0$. Suppose that for some $\lambda\geq0$, every $\varepsilon>0$ and all sufficiently large $N$, 
    \begin{equation}
    \label{eq:criterion averaged first moment}
    \sum_{h\leq N^\theta\log(2N)}\frac{1}{h}\sum_{r<\alpha N^\theta-|\delta|}|\CS_{h,\delta}(r)|
    \ll_{\theta,\varepsilon} N^{\frac{1}{2}+\theta+\frac{\lambda\theta}{2}+\varepsilon}, 
    \end{equation}
uniformly for $\delta\in(-1/2,1/2)$. Then the sequence $(\alpha n^\theta)_{n\in\NN}$ has Poissonian pair correlation whenever 
    \[
    \theta < \frac{1}{2+\lambda}. 
    \]
\end{proposition}

\begin{proof}
Suppose $\theta<1/(2+\lambda)$. Fix $s>0$ and put $\delta\coloneqq s/N$. For sufficiently large $N$, we have $0<\delta<1/2$. As in the reductions in Section~\ref{sec:counting}, we have 
    \[
    \Delta(s,N;\theta) \leq \sum_{r<\alpha N^\theta-\delta}|E_r|+O_\theta(s+N^\theta), 
    \]
where 
    \[
    E_r \coloneqq \sum_{n\leq X_r}\big(\psi(F_{r-\delta}(n))-\psi(F_{r+\delta}(n))\big). 
    \]
Here the error accounts for the sum-integral approximation and the boundary truncation. Using the triangle inequality, we apply the sawtooth-sum estimate in~\cite[Corollary~6.1]{B20}, which also holds for arbitrary finite intervals of integers, to each boundary curve, obtaining 
    \[
    E_r \ll \frac{X_r}{H}+\sum_{h=1}^{H}\frac{1}{h}(|\CS_{h,\delta}(r)|+|\CS_{h,-\delta}(r)|) 
    \]
for any positive integer $H$. Summing over $r$, taking $H\coloneqq\lfloor N^\theta\log(2N)\rfloor$ and using~\eqref{eq:criterion averaged first moment} gives 
    \begin{align*}
    \sum_{r<\alpha N^\theta-\delta}|E_r| &\ll \frac{1}{H}\sum_{r<\alpha N^\theta-\delta}X_r+\sum_{h=1}^H\frac{1}{h}\sum_{r<\alpha N^\theta-\delta}(|\CS_{h,\delta}(r)|+|\CS_{h,-\delta}(r)|) \\
    &\ll_{\theta,\varepsilon} \frac{1}{N^\theta\log(2N)}\sum_{r<\alpha N^\theta-\delta}X_r+N^{\frac{\theta(2+\lambda)+1}{2}+\varepsilon}, 
    \end{align*}
for any $\varepsilon>0$. Since $X_r\leq N$ and there are $O(N^\theta)$ contributing integer levels, 
    \[
    \sum_{r<\alpha N^\theta-\delta}X_r \ll N^{1+\theta}. 
    \]
It follows that 
    \[
    \sum_{r<\alpha N^\theta-\delta}|E_r| \ll_{\theta,\varepsilon} \frac{N}{\log(2N)}+N^{\frac{\theta(2+\lambda)+1}{2}+\varepsilon}, 
    \]
and hence 
    \[
    \Delta(s,N;\theta) \ll_{\theta,\varepsilon} \frac{N}{\log(2N)}+N^{\frac{\theta(2+\lambda)+1}{2}+\varepsilon}+s+N^\theta. 
    \]
Since $\theta<1/(2+\lambda)$, we may choose $\varepsilon>0$ sufficiently small so that $\Delta(s,N;\theta)=o(N)$ as $N\to\infty$ for every fixed $s>0$. By~\eqref{eq:reduction discrepancy bound} and Lemma~\ref{lem:total area}, 
    \[
    |\CC^\circ(s,N;\theta)-sN| \leq \Delta(s,N;\theta)+O_\theta(sN^{1-\theta}) = o(N)
    \]
as $N\to\infty$. This is precisely~\eqref{eq:reduction sufficient} and establishes the claim. 
\end{proof}

In the conjectural case $\lambda=0$, the hypothesis~\eqref{eq:criterion averaged first moment} asks for square-root cancellation in the sums $\CS_{h,\delta}$, on average over both the frequencies and the contributing levels, up to $N^\varepsilon$ losses. This would give Poissonian pair correlation throughout $0<\theta<1/2$. Unlike the discrepancy assumption in Proposition~\ref{prop:discrepancy criterion}, whose quantitative form is motivated by Huxley's estimate, the present argument derives $\Delta(s,N;\theta)=o(N)$ as $N\to\infty$ for every fixed $s>0$ from the hypothesis, without imposing a uniform quantitative discrepancy bound. 

By the Cauchy--Schwarz inequality, the averaged first-moment hypothesis of Proposition~\ref{prop:exponential-sum criterion} follows from the weighted second-moment estimate 
    \[
    \sum_{r<\alpha N^\theta-|\delta|}\sum_{h\leq N^\theta\log(2N)}\frac{|\CS_{h,\delta}(r)|^2}{h} \ll_{\theta,\varepsilon} N^{1+\theta+\lambda\theta+\varepsilon}, 
    \]
for every $\varepsilon>0$, with the same uniformity in $\delta$. This estimate may be more tractable, since expanding the square separates the diagonal contribution from the off-diagonal terms, where cancellation may be exploited. 

\bibliographystyle{amsplain}
\bibliography{references}

\end{document}